\documentclass[11pt,a4paper,reqno]{amsart}
\usepackage[T1]{fontenc}
\usepackage{lmodern,amssymb,mathtools}
\usepackage[expansion=false]{microtype}
\usepackage[a4paper,left=25mm,right=25mm,top=25mm,bottom=25mm,headsep=9mm]{geometry}
\usepackage[hidelinks,bookmarksnumbered=true,
 pdftitle={Hyperinvariant subspaces of contractions outside the class C00},
 pdfauthor={Laurian Suciu}]{hyperref}
\usepackage{bookmark,needspace}
\newtheorem{thm}{Theorem}[section]
\newtheorem{lem}[thm]{Lemma}
\newtheorem{cor}[thm]{Corollary}
\theoremstyle{definition}
\newtheorem{ex}[thm]{Example}
\makeatletter
\newcommand{\resultmark}[1]{\bookmark[level=2,dest=\@currentHref]{#1 \thethm}}
\makeatother
\newcommand{\HH}{\mathcal H}
\newcommand{\BH}{\mathcal B(\HH)}
\newcommand{\TT}{\mathbb T}
\newcommand{\DD}{\mathbb D}
\newcommand{\LL}{L^2(\TT,m;\HH)}
\newcommand{\LLL}{\mathcal L}
\newcommand{\KK}{\mathcal K}
\newcommand{\MM}{\mathcal M}
\newcommand{\norm}[1]{\lVert#1\rVert}
\newcommand{\sot}{\mathrm{s}\!-\!\lim}
\DeclareMathOperator{\dist}{dist}

\allowdisplaybreaks[1]
\numberwithin{equation}{section}
\title[Hyperinvariant subspaces of contractions]{Hyperinvariant subspaces of contractions\\ outside the class $C_{00}$}
\author[Laurian Suciu]{Laurian Suciu}
\address{Department of Mathematics and Informatics,\newline
\hspace*{\parindent}Lucian Blaga University of Sibiu, Sibiu, Romania}
\email{laurians2002@yahoo.com}
\date{}

\begin{document}

\begin{abstract}
Let $T$ be a nonscalar contraction on an infinite-dimensional complex
Hilbert space. We prove that $T$ has a nontrivial hyperinvariant
subspace if $T\notin C_{00}$. If exactly one of $T$ and $T^*$ is
strongly stable, this subspace can be chosen to have infinite
dimension and codimension. When $T^*$ is strongly stable and $T$ is
not, we construct a singular inner function $\theta$ such that
$\theta(\xi T)$ has nondense range for every $\xi\in\TT$.
Under the same hypotheses on $T$ and $T^*$, we obtain two strictly
decreasing chains of hyperinvariant subspaces for each fixed $\xi$.
Their orthogonal projections depend strongly continuously on $t\ge0$.
On a separable space we can choose the chains so that adjoining
the stable subspace of $T$ to each member of the first chain gives
the second chain, whose intersection is precisely that subspace.
\end{abstract}
\maketitle

\section{Introduction}
\begingroup
\setlength{\parskip}{3.5pt}

Let $T$ be a contraction on an infinite-dimensional complex Hilbert
space $\HH$. Recall that $T$ is strongly stable if $T^nx\to0$ for
every $x\in\HH$, and that $T\in C_{00}$ if both $T$ and $T^*$ are
strongly stable. Kubrusly asked whether every contraction outside
$C_{00}$ has a nontrivial invariant subspace
\cite[Question~1.2]{J}, \cite[Question~3]{K2}. He showed that this
problem is equivalent to the corresponding one for contractions
which are quasiaffine transforms of unitary operators
\cite[Theorem~3.2]{J}.

Recent counterexamples to the hyperinvariant subspace problem
illustrate the role of $C_{00}$. The bilateral weighted shift in M\"uller and
Tomilov \cite{MT} and the square of a multiplication operator in
Badea and O'Loughlin \cite{BO} have nontrivial invariant subspaces
but no nontrivial hyperinvariant subspaces. Both contractions lie
in $C_{00}$ (see the end of Section~\ref{exist}).

Our first main result, Theorem~\ref{main}, answers Kubrusly's
question. After the reduction in \cite[Proposition~2.1]{J},
the essential case is the one in which exactly one of $T$ and $T^*$
is strongly stable. Our Corollary~\ref{kubrusly} deals with the
equivalent formulation in terms of intertwining operators.

K\'erchy \cite{K01} studied the hyperinvariant subspace problem for
asymptotically nonvanishing contractions. More recently, he asked
whether an operator whose restriction to some invariant subspace
is similar to the unilateral shift of multiplicity one must have a
nontrivial hyperinvariant subspace \cite[Question~1]{L}.
Corollary~\ref{kerchy} answers this for operators similar to contractions.

Our second main result, Theorem~\ref{chain}, concerns continuous
chains of hyperinvariant subspaces and the role of the stable
subspace of $T$ in determining their intersection.
Our Corollary~\ref{compression} treats compressions to the orthogonal
differences along a chain.

In the essential case, duality lets us assume that $T^*$ is strongly stable and $T$ is not.
Following an idea of Gamal' \cite{G}, we use the asymptotic limit $A$ of $T$
and a vector-valued Fourier series to find two solutions of $\theta(\xi T^*)y=b$
for almost every $\xi\in\TT$. Their means differ, so
$\mathcal N(\theta(\xi T^*))$ is nontrivial on a set of positive measure.
Its orthogonal complement is hyperinvariant for $T$.

For a fixed nonconstant singular inner function $\theta$,
Theorem~\ref{criterion} requires weighted square summability
\eqref{square} along one orbit of $T^*$ starting at
$0\ne b\in\mathcal R(A^{1/2})$. For each such $b$, Lemma~\ref{scalar}
allows us to choose $\theta$ so that the series in \eqref{pseries} converges absolutely.
Theorem~\ref{every} estimates the projections of $Ah$ uniformly in $\xi$
for $h$ in the unit ball of a finite-dimensional subspace.
These estimates give the intersection formula in Theorem~\ref{chain}.
Example~\ref{limits} shows that the two chains may have different
intersections for every rotation.
\par\endgroup

\newpage
\section{Hyperinvariant subspaces}\label{exist}

We denote the kernel and range of an operator $B$ by
$\mathcal N(B)$ and $\mathcal R(B)$, respectively. For a contraction
$T\in\BH$ we define its asymptotic limit (see \cite{K}) by
\[
                        A=\sot_{n\to\infty}T^{*n}T^n .
\]
Taking strong limits in $T^*(T^{*n}T^n)T=T^{*(n+1)}T^{n+1}$
and evaluating the quadratic forms, we obtain
\begin{equation}\label{asym}
  T^*AT=A,\qquad
  \norm{A^{1/2}x}=\lim_n\norm{T^nx},\qquad
  \mathcal N(A)=\{x\in\HH:T^nx\to0\}.
\end{equation}
Thus $T$ is strongly stable if and only if $A=0$.
Its stable subspace $\mathcal N(A)$ is hyperinvariant, since
$\norm{T^nBx}\le\norm B\norm{T^nx}$ whenever $B\in\{T\}'$, that is, $BT=TB$.
By duality, the orthogonal complement of the stable subspace of
$T^*$ is also hyperinvariant for $T$.

We write $T\in C_{1\cdot}$ if $\mathcal N(A)=\{0\}$, $T\in C_{10}$
if, in addition, $T^*$ is strongly stable, and $T\in C_{01}$ if
$T^*\in C_{10}$.

Let $m$ denote normalized Lebesgue measure on $\TT$. Recall that
$H^\infty$ is the algebra of bounded analytic functions on $\DD$,
with the supremum norm. We need strong continuity in the rotation
parameter both for the operators in the functional calculus and
for their adjoints.

\begin{lem}\label{radial}\resultmark{Lemma}
Let $T\in\BH$ be a contraction such that $T^*$ is strongly stable.
For $f\in H^\infty$ and $\xi\in\TT$ both radial limits exist and satisfy
\[
 f(\xi T^*)=\sot_{r\uparrow1} f(r\xi T^*),\qquad
 f(\xi T^*)^*=\sot_{r\uparrow1} f(r\xi T^*)^* .
\]
The maps $\xi\mapsto f(\xi T^*)$ and $\xi\mapsto f(\xi T^*)^*$ are
strongly continuous on $\TT$. The map $f\mapsto f(\xi T^*)$ is a contractive
unital homomorphism into $\{T^*\}''$ for each $\xi\in\TT$.
Moreover, if $f(z)=\sum_{j\ge0}f_jz^j$, then for every $h\in\HH$,
\[
 f(\xi T^*)^*h=\sum_{j\ge0}\overline{f_j}\bar\xi^{\,j}T^jh
                        \quad\text{in }\LL .
\]
\end{lem}
\begin{proof}
In the backward shift model \cite{K} the map
\[
       (Jx)(z)=\sum_{n\ge0}z^n(I-TT^*)^{1/2}T^{*n}x
\]
is an isometry of $\HH$ into the Hardy space $H^2(\HH)$ satisfying
$JT^*=S^*J$, where $S$ is the shift on $H^2(\HH)$. Indeed, summing the squared norms
$\norm{T^{*n}x}^2-\norm{T^{*(n+1)}x}^2$ of the coefficients gives
$\norm x^2$ by strong stability of $T^*$.

For $w\in\overline\DD$ put $\varphi_w(z)=\overline{f(w\bar z)}$.
For $|w|<1$, using the power series of $f$ and $JT^*=S^*J$, we obtain
\begin{equation}\label{model}
 Jf(wT^*)=M_{\varphi_w}^*J,\qquad f(wT^*)^*=J^*M_{\varphi_w}J ,
\end{equation}
where $M_{\varphi_w}$ denotes multiplication by $\varphi_w$ on $H^2(\HH)$.

Since $H^\infty\subset H^2$, we have $\sum_{j\ge0}|f_j|^2<\infty$.
Thus for $w,w_0\in\overline\DD$, dominated convergence gives
\[
 \norm{\varphi_w-\varphi_{w_0}}_{H^2}^2
  =\sum_{j\ge0}|f_j|^2|w^j-w_0^j|^2\longrightarrow0
                       \quad(w\to w_0).
\]
For $v\in\HH$ and $\ell\ge0$,
\[
 \norm{(M_{\varphi_w}-M_{\varphi_{w_0}})z^\ell v}_{H^2(\HH)}
   =\norm{\varphi_w-\varphi_{w_0}}_{H^2}\norm v,\qquad
 M_{\varphi_w}^*(z^\ell v)=\sum_{j=0}^\ell f_jw^jz^{\ell-j}v .
\]
Hence both families are strongly continuous on vector polynomials.
Their common bound $\norm f_\infty$ allows us to pass by density to
all of $H^2(\HH)$.

Let $w=r\xi$ and let $r\uparrow1$. Since $J\HH$ is closed and invariant
under every $M_{\varphi_{r\xi}}^*$, it is invariant under
$M_{\varphi_\xi}^*$ as well. Taking limits in \eqref{model} gives
$f(\xi T^*)=J^*M_{\varphi_\xi}^*J$. The adjoints converge strongly
to $J^*M_{\varphi_\xi}J=f(\xi T^*)^*$. This also proves the asserted
continuity and contractivity. For $f,g\in H^\infty$, the products
$f(r\xi T^*)g(r\xi T^*)$ converge strongly to $f(\xi T^*)g(\xi T^*)$
since the first factors are uniformly bounded. For $r<1$ the product
equals $(fg)(r\xi T^*)$, proving multiplicativity. Linearity and
preservation of the identity are immediate. Every operator commuting
with $T^*$ commutes with the Taylor polynomials of $f(r\xi T^*)$,
hence with their norm limit and then with its strong limit $f(\xi T^*)$.

Finally, for $h\in\HH$, dominated convergence gives
$f(r\xi T^*)^*h\to f(\xi T^*)^*h$ in $\LL$. The series in the
statement converges in this space by orthogonality, since
$\sum_j|f_j|^2\norm{T^jh}^2\le\norm h^2\norm f_{H^2}^2$.
Its squared distance from $f(r\xi T^*)^*h$ is
\[
 \sum_{j\ge0}(1-r^j)^2|f_j|^2\norm{T^jh}^2
 \le\norm h^2\sum_{j\ge0}(1-r^j)^2|f_j|^2\longrightarrow0 .
\]
This identifies the two limits.
\end{proof}

For $f\in H^\infty$ put $\widetilde f(z)=\overline{f(\bar z)}$.
Taking adjoints in the radial power series gives
$\widetilde f(\bar\xi T)=f(\xi T^*)^*$, where the left hand side
is defined by the corresponding strong radial limit.

The relation between this calculus and $A$ is expressed by the
following identity. For separable $\HH$, Cassier and Fack obtain it
in the proof of \cite[Lemma~1(iv)]{CF} with the inner function
$z\mapsto\overline{\theta(\xi\bar z)}$. Their assumption that $T$
is completely nonunitary follows here from the strong stability of $T^*$.

\begin{lem}\label{inner}\resultmark{Lemma}
Let $T\in\BH$ be a contraction such that $T^*$ is strongly stable,
and let $\theta\in H^\infty$ be inner.
Then
\begin{equation}\label{identity}
        \theta(\xi T^*)A\theta(\xi T^*)^*=A\qquad(\xi\in\TT).
\end{equation}
For $b=Ah$ with $h\in\HH$, the continuous function $q(\xi)=A\theta(\xi T^*)^*h$
satisfies, for $\xi\in\TT$,
\begin{equation}\label{q}
   \theta(\xi T^*)q(\xi)=b,\qquad
   \int_\TT q\,dm=\overline{\theta(0)}\,b,\qquad
   \norm{q(\xi)}\le\norm A\norm h .
\end{equation}
If $A\ne0$, $\theta$ is singular inner and
$\mathcal N(\theta(\xi T^*))\ne\{0\}$ for some $\xi\in\TT$, then the orthogonal
complement of this kernel is hyperinvariant for $T$ and has
infinite dimension and infinite codimension.
\end{lem}
\begin{proof}
By Lemma~\ref{radial}, $\theta(\xi T^*)^*$ is a contraction
commuting with $T$ for every $\xi\in\TT$. Thus the limit in
\eqref{asym} gives, for $h\in\HH$,
\[
 \norm{A^{1/2}\theta(\xi T^*)^*h}
   =\lim_n\norm{\theta(\xi T^*)^*T^nh}\le\norm{A^{1/2}h}.
\]
Write $\theta(z)=\sum_{j\ge0}u_jz^j$. Applying $A^{1/2}$ to the
Fourier expansion in Lemma~\ref{radial} for $T$ gives, in $\LL$,
\begin{equation}\label{fourier}
 A^{1/2}\theta(\xi T^*)^*h
       =\sum_{j\ge0}\overline{u_j}\bar\xi^{\,j}A^{1/2}T^jh .
\end{equation}
Since $\theta$ is inner, $\sum_j|u_j|^2=\norm\theta_{H^2}^2=1$.
Also $T^{*j}AT^j=A$ by \eqref{asym}. Parseval's identity therefore yields
\[
 \int_\TT\norm{A^{1/2}\theta(\xi T^*)^*h}^2\,dm(\xi)
      =\sum_{j\ge0}|u_j|^2\norm{A^{1/2}T^jh}^2
      =\norm{A^{1/2}h}^2 .
\]
For each $h\in\HH$ the difference
$\norm{A^{1/2}h}^2-\norm{A^{1/2}\theta(\xi T^*)^*h}^2$
is nonnegative and continuous in $\xi$ by Lemma~\ref{radial}.
Its integral is zero, so it vanishes on $\TT$. Thus, for each $\xi$,
the two positive operators in \eqref{identity} have the same quadratic
form and are equal. Multiplying \eqref{fourier} by $A^{1/2}$ and
taking the constant coefficient gives the integral in \eqref{q}.
The first relation follows from \eqref{identity}, and the last from
$\norm{\theta(\xi T^*)^*}\le1$.

For $B\in\{T\}'$, the adjoint $B^*$ commutes with $\theta(\xi T^*)$
by Lemma~\ref{radial}. Thus $B^*$ leaves $\mathcal N(\theta(\xi T^*))$ invariant,
which proves hyperinvariance of its orthogonal complement for $T$.
In particular, the kernel is $T^*$-invariant. Suppose now that
$\theta$ is singular inner. Any nonzero
finite-dimensional $T^*$-invariant subspace of the kernel would
contain an eigenvector $y$ with $T^*y=\lambda y$. Strong stability of $T^*$
implies $|\lambda|<1$, whereas
\[
  0=\theta(\xi T^*)y
     =\lim_{r\uparrow1}\theta(r\xi\lambda)y
     =\theta(\xi\lambda)y\ne0
\]
because $\theta$ has no zeros in $\DD$. The kernel is therefore
infinite dimensional whenever it is nonzero.

\Needspace{9\baselineskip}
Finally, suppose $A\ne0$. If $A$ had finite rank, strong
stability of $T^*$ would give uniform convergence of $T^{*n}$ to zero on
the unit ball of $\mathcal R(A)$, contradicting
\[
   0<\norm A=\norm{T^{*n}AT^n}\le\norm{T^{*n}A}.
\]
By \eqref{identity}, $\mathcal R(A)\subseteq\mathcal R(\theta(\xi T^*))$.
Hence $\theta(\xi T^*)$ has infinite rank for every $\xi\in\TT$, and
the orthogonal complement of its kernel is infinite dimensional.
\end{proof}

We now use Lemma~\ref{inner} to obtain a criterion for the
existence of hyperinvariant subspaces. For a nonconstant singular
inner function $\theta$ write
\[
                  \frac1{\theta(z)}=\sum_{n\ge0}a_nz^n
                       \qquad(z\in\DD).
\]
In the separable case, Gamal' \cite{G} considers an absolutely continuous
polynomially bounded operator $T$ and an intertwining operator
$Y\colon\HH\to L^2(\tau,m)$ with dense range such that $YT=M_zY$,
where $\tau\subseteq\TT$ is a Borel set with $m(\tau)>0$. For $b=Y^*g\ne0$ the condition
$\sum_n |a_n|\norm{T^{*n}b}<\infty$ yields nonzero kernels for a
nonempty open set of rotations. Segres, Bachir and Ould Ahmed Mahmoud
use a related absolute summability condition in \cite[Theorem~18]{S}
and obtain a weighted square summability estimate in the quasinormal
case in \cite[Proposition~21]{S}.

We extend the construction of $q$ in Lemma~\ref{inner} to
$b\in\mathcal R(A^{1/2})$ and use the series for $1/\theta$ to
find a second solution of the equation $\theta(\xi T^*)y=b$.

\Needspace{7\baselineskip}
\begin{thm}\label{criterion}\resultmark{Theorem}
Let $T\in\BH$ be a contraction such that $T^*$ is strongly stable.
Let $\theta\in H^\infty$ be a nonconstant singular inner function and let $a_n$ be the Taylor
coefficients of $1/\theta$. If for some $0\ne b\in\mathcal R(A^{1/2})$ we have
\begin{equation}\label{square}
                  \sum_{n\ge0}|a_n|^2\norm{T^{*n}b}^2<\infty ,
\end{equation}
then there is a measurable set $E\subseteq\TT$ with $m(E)>0$
such that $\mathcal N(\theta(\xi T^*))^\perp$ is hyperinvariant for
$T$ and has infinite dimension and infinite codimension for every
$\xi\in E$. If $\sum_{n\ge0}|a_n|\norm{T^{*n}b}<\infty$, the set
$E$ can be chosen open.
\end{thm}
\begin{proof}
Write $b=A^{1/2}g$ with $g\perp\mathcal N(A)$. Since
$\overline{\mathcal R(A^{1/2})}=\mathcal N(A)^\perp$, we can choose
$h_j\in\HH$ with $A^{1/2}h_j\to g$. Then $Ah_j\to b$. By \eqref{identity}, for $y\in\HH$ we have
\[
 \norm{A\theta(\xi T^*)^*y}
 \le\norm{A^{1/2}}\,\norm{A^{1/2}\theta(\xi T^*)^*y}
 =\norm{A^{1/2}}\,\norm{A^{1/2}y}.
\]
Taking $y=h_j-h_k$ shows that $A\theta(\xi T^*)^*h_j$ converges
uniformly in $\xi\in\TT$ to a continuous function $q$. Passing to
the limit in \eqref{q}, we obtain
\[
       \theta(\xi T^*)q(\xi)=b\quad(\xi\in\TT),\qquad
       \int_\TT q\,dm=\overline{\theta(0)}\,b .
\]

By \eqref{square}, the orthogonal series below converges in $\LL$.
We define $p$ by the equality in $\LL$
\begin{equation}\label{pseries}
       p(\xi)=\sum_{n\ge0}a_n\xi^nT^{*n}b.
\end{equation}
Fix a strongly measurable representative of $p$.
For $0<r<1$ and $\xi\in\TT$ put $p_r(\xi)=\sum_{n\ge0}a_nr^n\xi^nT^{*n}b$.
By Parseval's identity and dominated convergence, using \eqref{square}, we get
\[
  \norm{p-p_r}_2^2=\sum_{n\ge0}(1-r^n)^2 |a_n|^2
                         \norm{T^{*n}b}^2\longrightarrow0
                      \qquad(r\uparrow1).
\]
Since $\norm{r\xi T^*}<1$, the power series for $\theta$ and
$1/\theta$ converge absolutely in operator norm at $r\xi T^*$.
Their product gives $\theta(r\xi T^*)p_r(\xi)=b$. Thus
\begin{equation}\label{radialbound}
 \norm{\theta(r\xi T^*)p(\xi)-b}
 =\norm{\theta(r\xi T^*)\bigl(p(\xi)-p_r(\xi)\bigr)}
 \le \norm{p(\xi)-p_r(\xi)} .
\end{equation}

Fix $0<r_j\uparrow1$. Approximation of $p$ by simple functions
gives measurability in \eqref{radialbound}. For each $\xi$,
$\theta(r_j\xi T^*)p(\xi)\to\theta(\xi T^*)p(\xi)$ by
Lemma~\ref{radial}, since $p(\xi)$ is fixed. Applying Fatou's lemma
to the squares on the left of \eqref{radialbound}, we obtain
\[
 \begin{aligned}
 \int_\TT\norm{\theta(\xi T^*)p(\xi)-b}^2\,dm(\xi)
 &\le \liminf_{j\to\infty}
       \int_\TT\norm{\theta(r_j\xi T^*)p(\xi)-b}^2\,dm(\xi)\\
 &\le \liminf_{j\to\infty}\norm{p-p_{r_j}}_2^2=0 .
 \end{aligned}
\]
Thus $\theta(\xi T^*)p(\xi)=b$ almost everywhere. Comparing the
constant coefficients of $p$ and $q$ gives
\begin{equation}\label{mean}
 \int_\TT(p-q)\,dm
    =\frac{1-|\theta(0)|^2}{\theta(0)}\,b\ne0
\end{equation}
since $0<|\theta(0)|<1$. Hence the measurable set
\[
 E=\{\xi\in\TT:\theta(\xi T^*)p(\xi)=b,\ p(\xi)\ne q(\xi)\}
\]
has positive measure. For $\xi\in E$, $0\ne p(\xi)-q(\xi)\in
\mathcal N(\theta(\xi T^*))$. Since $b\ne0$ implies $A\ne0$,
Lemma~\ref{inner} proves the first assertion.

Under absolute summability we take the continuous sum in
\eqref{pseries} as $p$. Then $p_r\to p$ uniformly, so
\eqref{radialbound} gives the equation everywhere
and $E=\{\xi\in\TT:p(\xi)\ne q(\xi)\}$ is open. This completes the proof.
\end{proof}

\Needspace{7\baselineskip}
We can also estimate $m(E)$ from below. For $b=Ah$ take
$q(\xi)=A\theta(\xi T^*)^*h$. Writing
$\theta(z)=\sum_{j\ge0}u_jz^j$, we see from \eqref{fourier} and
$T^{*j}AT^j=A$ that $q$ has no positive frequencies and
$T^{*j}\widehat q(-j)=\overline{u_j}b$ for $j\ge0$.
Both properties extend to $b\in\mathcal R(A^{1/2})$ by the
uniform approximation in the proof. Thus only the constant
terms contribute to
\[
 \langle p,q\rangle_{\LL}
   =\langle b/\theta(0),\overline{\theta(0)}b\rangle=\norm b^2 .
\]
By Cauchy--Schwarz,
\[
 \left\|\int_\TT(p-q)\,dm\right\|^2
 \le m(E)\norm{p-q}_2^2
 =m(E)\bigl(\norm p_2^2+\norm q_2^2-2\norm b^2\bigr).
\]
For $b=Ah$, the relations \eqref{mean} and \eqref{q}, together with
Parseval's identity, give
\[
 m(E)\ge
 \frac{(1-|\theta(0)|^2)^2\,\norm b^2}
 {|\theta(0)|^2\bigl(\sum_{n\ge0}|a_n|^2\norm{T^{*n}b}^2
             +\norm A^2\norm h^2-2\norm b^2\bigr)} .
\]
The denominator is positive since $\norm{p-q}_2>0$.

\Needspace{7\baselineskip}
To apply Theorem~\ref{criterion}, we need to choose $\theta$ for a given
orbit of $T^*$. We construct a singular measure that also allows us
to prescribe $\theta(0)\in(0,1)$ and to make the nonconstant part
of \eqref{pseries} uniformly small. This additional control will be
used in Section~\ref{chains}.

For a finite positive measure $\mu$ on $\TT$ we write
\[
 H_\mu(z)=\int_\TT\frac{\zeta+z}{\zeta-z}\,d\mu(\zeta),\qquad
 \widehat\mu(n)=\int_\TT\bar\zeta^{\,n}\,d\mu(\zeta).
\]
If $\mu$ is singular, $\operatorname{Re}H_\mu$ is its Poisson
integral and has radial limit zero $m$-almost everywhere. Thus
$\exp(-cH_\mu)$ is singular inner for $c>0$ (see \cite{Du}).

\Needspace{7\baselineskip}
\begin{lem}\label{scalar}\resultmark{Lemma}
Let $(d_n)_{n\ge1}$ be a sequence of nonnegative real numbers
tending to zero, and let $c,\varepsilon>0$. Then there is an
atomless probability measure $\mu$ supported on a compact null
subset of $\TT$ such that, for $\theta=\exp(-cH_\mu)$,
\begin{equation}\label{small}
       \frac1{\theta(z)}=\sum_{n\ge0}a_nz^n,\qquad
       a_0=e^c,\qquad a_n\ge0,\qquad
       \sum_{n\ge1}d_na_n<\varepsilon .
\end{equation}
\end{lem}
\begin{proof}
We shall choose a singular measure for which the partial sums of
the coefficients of $1/\theta=\exp(cH_\mu)$ can be controlled at
a sequence of indices $n_k$. The point is that the bound up to
$n_{k+1}-1$ will depend on $k$ but not on the size of $n_{k+1}$.
This allows us to choose the indices using only the decay of $(d_n)$.

Choose integers $s_1\ge2$ and $s_{k+1}\ge s_k+2$ successively
so that, with $n_k=4^{s_k-1}$,
\begin{equation}\label{blocks}
    e^{c(2\cdot4^k-1)}\sup_{n\ge n_k}d_n<2^{-k}\varepsilon
                            \qquad(k\ge1).
\end{equation}
At step $k$ the exponential factor is fixed, whereas the supremum
tends to zero as $s_k\to\infty$.

Let $\nu$ be the distribution of a random number in $[0,1]$ whose
base-four digits in positions $s_1,s_2,\ldots$ are zero and whose
remaining digits are independent and uniform on $\{0,1,2,3\}$.
Prescribing the first $m$ free digits gives a set of probability
$4^{-m}$. There are infinitely many free digits and a point has at
most two expansions, so $\nu$ has no atoms.

Let $\mu$ be the image of $\nu\times\nu$ under
$(x,y)\mapsto e^{2\pi i(x-y)}$. For fixed $y$ the inverse image of
any point under $x\mapsto e^{2\pi i(x-y)}$ is finite. Thus $\mu$
has no atoms by Fubini's theorem. The same theorem gives
\begin{equation}\label{positive}
 \widehat\mu(n)=\int_0^1\!\!\int_0^1 e^{-2\pi i n(x-y)}\,d\nu(x)\,d\nu(y)
      =\left|\int_0^1 e^{-2\pi i n x}\,d\nu(x)\right|^2\ge0 .
\end{equation}
Multiplication by $n_k$ moves the digit in position $s_k$ to
the first place after the radix point. Thus $n_kx\in\mathbb Z+[0,1/4]$
for $\nu$-almost every $x$. Subtracting the corresponding relation
for $y$ shows that $\mu$ is supported on the compact set
\[
 \bigcap_{k\ge1}\{e^{2\pi it}:\dist(n_kt,\mathbb Z)\le1/4\}.
\]
Apart from endpoints, the $k$th condition says that the $s_k$th
base-four digit of $t$ is either $0$ or $3$. Under Lebesgue measure
these digits are independent, so the first $k$ conditions hold on
a set of measure $2^{-k}$. Hence the intersection has measure zero.

Fix $k\ge0$ and put $\ell=n_{k+1}=4^{s_{k+1}-1}$. Partition $[0,1)$
into the intervals $[j/\ell,(j+1)/\ell)$, $0\le j<\ell$. In the
sums below, $j$ runs only over those intervals of positive
$\nu$-measure. Each interval specifies the first $s_{k+1}-1$ digits,
of which exactly $k$ are fixed at zero. There are therefore
$4^{s_{k+1}-1-k}=\ell/4^k$ admissible intervals, each of mass
$4^k/\ell$. Endpoints have zero mass.

Conditioned on any admissible initial string, the remaining digits
have the same distribution. Hence translation by $j/\ell$ carries
the restriction of $\nu$ to $[0,1/\ell)$ onto its restriction to
$[j/\ell,(j+1)/\ell)$. Splitting the Fourier integral accordingly gives
\[
 \int_0^1 e^{-2\pi i n x}\,d\nu(x)
 =\left(\int_0^{1/\ell} e^{-2\pi i n x}\,d\nu(x)\right)
       \sum_j e^{-2\pi i n j/\ell}.
\]
The first factor has modulus at most $\nu([0,1/\ell])=4^k/\ell$.
For the second factor we expand the square and sum over a full
period to obtain
\[
 \sum_{n=0}^{\ell-1}\left|\sum_j e^{-2\pi i n j/\ell}\right|^2
   =\sum_{j,j'}\sum_{n=0}^{\ell-1}e^{-2\pi i n(j-j')/\ell}
   =\ell\,\frac{\ell}{4^k}.
\]
Indeed, the inner geometric sum vanishes unless $j-j'$ is divisible
by $\ell$. Since $0\le j,j'<\ell$, only the $\ell/4^k$ diagonal
pairs remain, and each contributes $\ell$. Combining these two
estimates with \eqref{positive}, we obtain
\begin{equation}\label{finite}
 \sum_{n=0}^{\ell-1}\widehat\mu(n)
 \le\left(\frac{4^k}{\ell}\right)^2
    \sum_{n=0}^{\ell-1}\left|\sum_j e^{-2\pi i n j/\ell}\right|^2
 =\left(\frac{4^k}{\ell}\right)^2\ell\,\frac{\ell}{4^k}=4^k .
\end{equation}

It remains to pass from the Fourier coefficients of $\mu$ to the
Taylor coefficients of $1/\theta$. Since
$H_\mu(z)=1+2\sum_{n\ge1}\widehat\mu(n)z^n$, \eqref{positive}
implies that $a_0=e^c$ and all $a_n$ are nonnegative. Put
\[
 p_\ell(z)=1+2\sum_{n=1}^{\ell-1}\widehat\mu(n)z^n .
\]
As $H_\mu-p_\ell$ vanishes to order at least $\ell$ at zero,
$\exp(c(H_\mu-p_\ell))=1+O(z^\ell)$. Thus $\exp(cp_\ell)$ and
$\exp(cH_\mu)$ have the same coefficients through degree $\ell-1$.
The former is entire and all its coefficients are nonnegative.
We may therefore sum its Taylor series at $1$ to get
\[
 \sum_{n=0}^{\ell-1}a_n
 \le \exp(cp_\ell(1))
 =\exp\left(c\left(2\sum_{n=0}^{\ell-1}\widehat\mu(n)-1\right)\right)
 \le e^{c(2\cdot4^k-1)},
\]
where we used $\widehat\mu(0)=1$ and \eqref{finite}.

\Needspace{7\baselineskip}
For $k=0$ the bound is $e^c=a_0$, so $a_n=0$ for $0<n<n_1$.
For $k\ge1$, nonnegativity and \eqref{blocks} now give
\[
 \sum_{n=n_k}^{n_{k+1}-1}d_na_n
 \le\left(\sup_{n\ge n_k}d_n\right)\sum_{n=0}^{n_{k+1}-1}a_n
 \le e^{c(2\cdot4^k-1)}\sup_{n\ge n_k}d_n<2^{-k}\varepsilon .
\]
Summing over $k\ge1$ proves \eqref{small}.
\end{proof}

In any base $b\ge3$ the same argument gives the measure bound
$(2/b)^k$ and replaces $4^k$ in \eqref{finite} by $b^k$.
Base four amounts to fixing pairs of consecutive binary digits.

For a related construction of measures on null sets with square-summable
Fourier coefficients relative to prescribed weights, see
K\"orner \cite[Theorem~1.5 and the end of Section~2.3]{Ko}.
Ransford \cite{Ra} showed that $\max_{|z|=r}|1/\theta(z)|$ can grow
arbitrarily slowly as $r\uparrow1$. Here \eqref{finite} gives direct
control of the weighted sum of the Taylor coefficients of $1/\theta$
in \eqref{small}.

For a given nonnegative null sequence $(d_n)$, the weaker condition
$(a_nd_n)\in\ell^2$ can also be obtained from Esterle's theorem on
weighted shifts \cite[Theorem~5.7]{E} together with the choice of
a dissymmetric weight in Gamal' \cite{G}.

\Needspace{7\baselineskip}
Our first main result covers the classes $C_{10}$ and $C_{01}$ and allows
the operator that is not strongly stable to have nonzero stable vectors.

\begin{thm}\label{main}\resultmark{Theorem}
Let $T$ be a contraction on $\HH$. If exactly one of $T$ and
$T^*$ is strongly stable, then $T$ has a hyperinvariant subspace
of infinite dimension and infinite codimension.

Consequently, every nonscalar contraction outside $C_{00}$ has
a nontrivial hyperinvariant subspace.
\end{thm}
\begin{proof}
Suppose first that $T^*$ is strongly stable and $T$ is not.
By \eqref{asym}, $A\ne0$. Choose $0\ne b\in\mathcal R(A)$ and apply
Lemma~\ref{scalar} with $d_n=\norm{T^{*n}b}\to0$ and $c=\varepsilon=1$.
For the resulting singular inner function $\theta$ we have
$\theta(0)=e^{-1}$ and, by \eqref{small},
\[
  \sum_{n\ge0}|a_n|\norm{T^{*n}b}
   =e\norm b+\sum_{n\ge1}a_nd_n<e\norm b+1 .
\]
Since $b\in\mathcal R(A^{1/2})$, the absolute summability case of
Theorem~\ref{criterion} gives the required subspace for every
rotation in a nonempty open subset of $\TT$.

If $T$ is strongly stable and $T^*$ is not, apply the preceding
argument to $T^*$ and take the orthogonal complement of the
resulting subspace. It is hyperinvariant for $T$ since
$B\in\{T\}'$ implies $B^*\in\{T^*\}'$, and its dimension and
codimension are interchanged.

\Needspace{7\baselineskip}
Suppose finally that neither $T$ nor $T^*$ is strongly stable and
that $T$ is nonscalar. For separable $\HH$ the conclusion follows
from Kubrusly \cite[Proposition~2.1]{J}. In the general case, choose
$x\in\HH$ with $Tx\notin\mathbb Cx$ and vectors $u,v$ such that
$T^nu\not\to0$ and $T^{*n}v\not\to0$. Adjoin $x,u,v$ to a countably
infinite orthonormal set and take the closed linear span of all
vectors obtained from this set by applying finite products of $T$
and $T^*$, including the empty product $I$. The resulting subspace
$\KK$ is separable, infinite dimensional and reducing for $T$.
The choice of $x,u,v$ ensures that \cite[Proposition~2.1]{J} applies
to $T|_\KK$. Let $\MM$ be a nontrivial hyperinvariant subspace for
this restriction.

For $0\ne y\in\MM$ consider the closed subspace
\[
   \overline{\{T\}'y}=\overline{\{By:B\in\BH,\ BT=TB\}} .
\]
It contains $y$ and is hyperinvariant for $T$, since $\{T\}'$ is a
unital algebra. For each $B\in\{T\}'$, the compression
$P_\KK B|_\KK$ commutes with $T|_\KK$. Indeed, since $P_\KK T=TP_\KK$,
\[
 \begin{aligned}
 (P_\KK B|_\KK)(T|_\KK)
   &=P_\KK BT|_\KK=P_\KK TB|_\KK\\
   &=TP_\KK B|_\KK=(T|_\KK)(P_\KK B|_\KK).
 \end{aligned}
\]
By hyperinvariance of $\MM$ for $T|_\KK$, we have $P_\KK By\in\MM$.
Thus for every $z\in\KK\ominus\MM$,
\[
 \langle By,z\rangle=\langle P_\KK By,z\rangle=0 .
\]
Hence $\overline{\{T\}'y}$ is proper, since
\[
 \{0\}\ne\KK\ominus\MM\subseteq
 \bigl(\overline{\{T\}'y}\bigr)^\perp .\qedhere
\]
\end{proof}

The scalar exception is necessary for hyperinvariance, since the
commutant of a scalar unitary is $\BH$. Every line is then invariant.
Thus Theorem~\ref{main} answers Kubrusly's question
\cite[Question~1.2]{J} for invariant subspaces in full, including
the hyponormal case \cite[Questions~3 and~6]{K2}.
For comparison, Aznay, Chabbabi and Zariouh \cite[Theorem~1]{ACZ}
have recently announced an invariant subspace theorem for paranormal operators,
a class containing all hyponormal operators, without any
stability assumption.

\Needspace{7\baselineskip}
We now answer Questions~1.3 and~3.1 of Kubrusly in the formulation
of \cite[Remark~3.3]{J}.

\Needspace{7\baselineskip}
\begin{cor}\label{kubrusly}\resultmark{Corollary}
Let $T$ be a nonscalar contraction on $\HH$ and $V$ a contraction
of class $C_{1\cdot}$ on $\KK$. If $ZT=VZ$ for some nonzero
$Z\in\mathcal B(\HH,\KK)$, then $T$ has a nontrivial hyperinvariant
subspace. In particular, this holds if $T$ is a quasiaffine
transform of a unitary operator.
\end{cor}
\begin{proof}
For $Zx\ne0$ we have $\norm Z\lim_n\norm{T^nx}\ge\lim_n\norm{V^nZx}>0$.
Apply Theorem~\ref{main} and note that every unitary belongs to $C_{1\cdot}$.
\end{proof}

\Needspace{7\baselineskip}
We turn to K\'erchy's Question~1 in \cite{L}, which is posed for
arbitrary bounded operators.

\begin{cor}\label{kerchy}\resultmark{Corollary}
Suppose that $T$ is similar to a contraction and that its restriction
to an invariant subspace is similar to the unilateral shift $S$ of
multiplicity one. Then $T$ has a nontrivial hyperinvariant subspace.
\end{cor}
\begin{proof}
Similarity transports the commutant and the invariant subspace,
so we may assume that $T$ is a contraction. By hypothesis there
is a bounded operator $W\colon H^2\to\HH$ with $TW=WS$ and
$\norm{Wf}\ge a\norm f$ for some $a>0$. Hence
\[
              \norm{T^nWf}=\norm{WS^nf}\ge a\norm f
                          \qquad(n\ge0).
\]
Thus $T$ is nonscalar and fails to be strongly stable. The conclusion
follows from Theorem~\ref{main}.
\end{proof}

Theorem~\ref{main} also gives the conclusions of
\cite[Corollaries~2--4]{L}, derived there under an affirmative
answer to K\'erchy's Question~1. Indeed, an asymptotically
nonvanishing contraction lies outside $C_{00}$, and the scalar
unitaries are not absolutely continuous. K\'erchy and Szalai \cite[Theorem~8]{KS}
proved that every quasianalytic contraction belongs to $C_{10}$.
On a separable space, Theorem~\ref{chain} therefore gives a continuous
chain with zero intersection for every such contraction, without
assuming asymptotic cyclicity.

\Needspace{6\baselineskip}
The bilateral shift in M\"uller and Tomilov
\cite[Section~3 and Theorem~5.2]{MT} has no nontrivial hyperinvariant
subspace. Its weights satisfy $\norm{\beta_k}_\infty\le e^{-4|k|}$,
so the norm of its square is at most $e^{-4}$. It thus belongs to $C_{00}$,
as do Badea's quasinilpotent examples \cite[Theorem~A]{Ba} after normalization.
Badea and O'Loughlin \cite[Theorems~A and~B]{BO} construct a
quasinilpotent contraction whose square has a continuum of nontrivial
invariant subspaces but no nontrivial hyperinvariant subspace.
Indeed, a hyperinvariant subspace for the square would be invariant
for the original operator, which has no nontrivial invariant subspace.
The square belongs to $C_{00}$ by quasinilpotence.

Kmita and Lizama \cite[Theorem~A]{KL}, \cite[Theorem~A]{KL2} report
contractions without nontrivial invariant subspaces with spectra
$\{1\}$ and $[0,1]$, respectively. Both belong to $C_{00}$ although
$\norm{T^n}=1$ for all $n$. As noted in \cite{KL} for the first example,
the Katznelson--Tzafriri theorem \cite{KT} gives
$\norm{T^n(I-T)}=\norm{T^{*n}(I-T^*)}\to0$ in both cases,
and the absence of invariant lines and hyperplanes makes both ranges
$\mathcal R(I-T)$ and $\mathcal R(I-T^*)$ dense.

The examples of Badea, Calderaro, Noor and Reis \cite[Corollary~B1]{BCNR}
with no nontrivial closed invariant convex set cannot be contractions,
since every contraction leaves the closed unit ball invariant.

\Needspace{7\baselineskip}
\section{Continuous chains of hyperinvariant subspaces}\label{chains}

To explain the role of the projection estimate \eqref{estimate} in
Theorem~\ref{chain}, consider first the separable case. We seek a decreasing chain with intersection
$\mathcal N(A)$. We include
$\mathcal N(A)$ in each member of the chain, so the corresponding
projections fix this subspace. It remains to make them converge
strongly to zero on $\overline{\mathcal R(A)}=\mathcal N(A)^\perp$.

Recall that Theorem~\ref{criterion} separates two solutions on a set
of positive measure. We now use Lemma~\ref{scalar} to control the
nonconstant part of \eqref{pseries} for all rotations at once.
The factor $e^{-c}$ in \eqref{estimate} will make the projections
of $Ah$ uniformly small for $h$ in the unit ball of any prescribed
finite-dimensional subspace.

When $T^*$ is strongly stable, associate with each inner
function $\theta$ the subspaces
\begin{equation}\label{twoM}
    \MM_\xi=\mathcal N\bigl(\theta(\xi T^*)\bigr)^\perp,\qquad
    \LLL_\xi=\overline{\mathcal N(A)+\MM_\xi}
                         \qquad(\xi\in\TT).
\end{equation}
Both subspaces are hyperinvariant for $T$ by Lemma~\ref{radial}
and hyperinvariance of $\mathcal N(A)$.
The second family allows us to prescribe the intersection of the
chains in Theorem~\ref{chain}. For $T\in C_{10}$ the two families
coincide.

\Needspace{7\baselineskip}
\begin{thm}\label{every}\resultmark{Theorem}
Let $T\in\BH$ be a contraction such that $T^*$ is strongly stable
and $A\ne0$. Given a finite-dimensional
subspace $\mathcal E\subseteq\HH$ and $c,\varepsilon>0$, there exists an
atomless probability measure $\mu$ supported on a compact null
subset of $\TT$ such that, for $\theta=\exp(-cH_\mu)$, the
subspaces $\LLL_\xi$ in \eqref{twoM} satisfy
\begin{equation}\label{estimate}
  \sup_{\xi\in\TT}\norm{P_{\LLL_\xi}Ah}
           \le e^{-c}(\norm A+\varepsilon)\norm h
                      \qquad(h\in \mathcal E).
\end{equation}
The same estimate holds for $\MM_\xi$ since $\MM_\xi\subseteq\LLL_\xi$.
Moreover, $\theta$ can be chosen to have real Taylor coefficients.
\end{thm}
\begin{proof}
Put $d_n=\norm{(T^{*n}A)|_{\mathcal E}}$. For an orthonormal basis
$h_1,\ldots,h_m$ of $\mathcal E$, the Cauchy--Schwarz inequality and strong stability of $T^*$ give
\[
  d_n^2\le\sum_{j=1}^m\norm{T^{*n}Ah_j}^2\longrightarrow0 .
\]
Apply Lemma~\ref{scalar} to $(d_n)$ with the given $c$ and $\varepsilon$.
This fixes $\mu$ independently of $h$ and $\xi$. By \eqref{small},
the coefficients $a_n$ of $1/\theta$ satisfy
$a_0=e^c$, $a_n\ge0$ and $\sum_{n\ge1}a_nd_n<\varepsilon$.
In particular, $\theta$ has real Taylor coefficients.

For $h\in \mathcal E$ let $p$ be given by \eqref{pseries} with $b=Ah$.
Since $\norm{T^{*n}Ah}\le d_n\norm h$, the series converges absolutely
and uniformly in $\xi$, and
\[
 \sup_{\xi\in\TT}\norm{p(\xi)-e^cAh}
 \le\sum_{n\ge1}a_n\norm{T^{*n}Ah}
 \le\Bigl(\sum_{n\ge1}a_nd_n\Bigr)\norm h\le\varepsilon\norm h .
\]
Likewise $\sup_{\xi\in\TT}\norm{p(\xi)-p_r(\xi)}
\le\norm h\sum_{n\ge1}(1-r^n)a_nd_n\to0$ as $r\uparrow1$.
Hence \eqref{radialbound} and Lemma~\ref{radial} give $\theta(\xi T^*)p(\xi)=Ah$ for every $\xi$.
By \eqref{q}, $q(\xi)=A\theta(\xi T^*)^*h$ satisfies the same equation
and $\norm{q(\xi)}\le\norm A\norm h$.

Both $Ah$ and $q(\xi)$ lie in $\mathcal N(A)^\perp$. This space is
$T^*$-invariant since $\mathcal N(A)$ is $T$-invariant. It therefore
contains $p(\xi)$ as well. Hence, by \eqref{twoM}, we have
\[
  p(\xi)-q(\xi)\in\mathcal N(A)^\perp\cap\mathcal N(\theta(\xi T^*))
                         =\LLL_\xi^\perp .
\]
Consequently $P_{\LLL_\xi}p(\xi)=P_{\LLL_\xi}q(\xi)$, and
\[
 \begin{aligned}
 e^c\norm{P_{\LLL_\xi}Ah}
 &=\norm{P_{\LLL_\xi}\bigl(e^cAh-p(\xi)+q(\xi)\bigr)}\\
 &\le\norm{e^cAh-p(\xi)}+\norm{q(\xi)}
 \le(\varepsilon+\norm A)\norm h .
 \end{aligned}
\]
Dividing by $e^c$ and taking the supremum over $\xi$ gives the estimate \eqref{estimate}.
\end{proof}

The factor $e^{-c}$ in \eqref{estimate} is sharp. Indeed, take
$T=S$ on $H^2$ and let $\mathcal E$ be the space of constant functions.
Then $A=I$ and $\LLL_\xi=\MM_\xi$. For every $\mu$ as in
Theorem~\ref{every}, \eqref{identity} shows that $\theta(\xi S^*)$
is a coisometry, so $P_{\LLL_\xi}=\theta(\xi S^*)^*\theta(\xi S^*)$.
Since $S^*1=0$, we have
\[
  \norm{P_{\LLL_\xi}1}=\norm{\theta(\xi S^*)1}
    =|\theta(0)|=e^{-c}\qquad(\xi\in\TT).
\]
Thus any factor replacing $e^{-c}$ in \eqref{estimate} for all
$\varepsilon>0$ must be at least $e^{-c}$, by letting
$\varepsilon\downarrow0$.

For a non-stable pure subnormal contraction $T$ on a separable space,
Gamal' \cite{G2} obtained a singular inner function $\theta$ such that
$\theta(T)$ has nondense range. When $m$ is a scalar spectral measure
for the unitary part of the minimal normal extension of $T$, she also
showed that $\theta$ can be chosen so that $\theta(\xi T)$ has nondense
range for all $\xi$ in a nonempty open subarc of $\TT$.
Under our hypotheses a single function works for every rotation,
with a uniform lower bound for the distance of a fixed unit vector
from the corresponding closed subspaces.

\Needspace{7\baselineskip}
\begin{cor}\label{separation}\resultmark{Corollary}
Let $T\in\BH$ be a contraction such that $T^*$ is strongly stable
and $A\ne0$. There exist a singular
inner function $\theta=\exp(-H_\mu)$, with $\mu$ as in
Theorem~\ref{every}, and a unit vector $u\in\mathcal N(A)^\perp$ such that
\[
   \inf_{\xi\in\TT}\dist(u,\MM_\xi)
   \ge\inf_{\xi\in\TT}\dist(u,\LLL_\xi)>0.
\]
For every $\xi\in\TT$ both $\MM_\xi$ and $\LLL_\xi$ have infinite
dimension and infinite codimension. Moreover,
$\MM_\xi=\overline{\mathcal R(\theta(\bar\xi T))}$.
If $T\in C_{10}$, then $\theta(\bar\xi T)$ is injective.
\end{cor}
\begin{proof}
Choose a unit vector $h$ with $\norm{Ah}>\norm A/2$. Since
$e\norm{Ah}>\norm A$, we may apply Theorem~\ref{every} with
$\mathcal E=\mathbb Ch$, $c=1$ and $0<\varepsilon<e\norm{Ah}-\norm A$.
For $u=Ah/\norm{Ah}\in\mathcal N(A)^\perp$, \eqref{estimate} gives
\[
  \sup_{\xi\in\TT}\norm{P_{\LLL_\xi}u}
       \le\frac{\norm A+\varepsilon}{e\norm{Ah}}<1 .
\]
Thus $\dist(u,\LLL_\xi)^2=1-\norm{P_{\LLL_\xi}u}^2$ is bounded
away from zero uniformly in $\xi$. Since $\MM_\xi\subseteq\LLL_\xi$,
the same conclusion holds for $\dist(u,\MM_\xi)$.

Fix $\xi\in\TT$. By \eqref{twoM} and the preceding estimate,
\[
 \{0\}\ne\LLL_\xi^\perp
 =\mathcal N(A)^\perp\cap\mathcal N(\theta(\xi T^*))
 \subseteq\MM_\xi^\perp .
\]
Since $\LLL_\xi$ is $T$-invariant, $\LLL_\xi^\perp$ is
$T^*$-invariant. If it were finite dimensional, it would contain
an eigenvector $y$ of $T^*$ with eigenvalue $\lambda\in\DD$ by
strong stability. But then
$0=\theta(\xi T^*)y=\theta(\xi\lambda)y$, which is impossible
since $\theta$ has no zeros in $\DD$. Hence both subspaces have
infinite codimension. Then Lemma~\ref{inner} gives $\dim\MM_\xi=\infty$,
and therefore $\dim\LLL_\xi=\infty$ as well.

By Theorem~\ref{every} the coefficients of the chosen $\theta$ are
real, so Lemma~\ref{radial} gives
\[
     \theta(\bar\xi T):=\sot_{r\uparrow1}\theta(r\bar\xi T)
                =\theta(\xi T^*)^* .
\]
The range formula for $\MM_\xi$ now follows from \eqref{twoM}.
By \eqref{identity}, $\mathcal N(\theta(\bar\xi T))\subseteq\mathcal N(A)$.
Thus $\theta(\bar\xi T)$ is injective when $T\in C_{10}$.
\end{proof}

Corollary~\ref{separation} thus gives a second proof of the first
assertion of Theorem~\ref{main}, by duality when $T$ is strongly
stable. Both proofs use Lemma~\ref{scalar}. Here the uniform estimate
\eqref{estimate} yields the conclusion for every rotation.

We next construct the chains by keeping the measure fixed and varying the
parameter in the exponential. Suppose that $T^*$ is
strongly stable and $A\ne0$. For a singular probability measure
$\sigma$ on $\TT$ let
\[
  \Theta_t=\exp(-tH_\sigma),\qquad F_{\xi,t}=\Theta_t(\xi T^*)
                   \qquad(t\ge0,\ \xi\in\TT).
\]
As in \eqref{twoM}, put
\begin{equation}\label{chainsdef}
     \MM_{\xi,t}=\mathcal N(F_{\xi,t})^\perp,\qquad
     \LLL_{\xi,t}=\overline{\mathcal N(A)+\MM_{\xi,t}}.
\end{equation}
These subspaces are hyperinvariant for $T$. By Lemma~\ref{radial}, we obtain
\begin{equation}\label{semi}
 F_{\xi,0}=I,\qquad F_{\xi,s+t}=F_{\xi,s}F_{\xi,t}=F_{\xi,t}F_{\xi,s}\quad(s,t\ge0,\ \xi\in\TT).
\end{equation}
Thus $\MM_{\xi,0}=\LLL_{\xi,0}=\HH$. Since
$\mathcal N(F_{\xi,s})\subseteq\mathcal N(F_{\xi,s+t})$,
both families decrease with $t$.

Put $\varphi_{\xi,t}(z)=\overline{\Theta_t(\xi\bar z)}$. Then
$\MM_{\xi,t}=\overline{\mathcal R(\varphi_{\xi,t}(T))}$ by
Lemma~\ref{radial}. For $C_{10}$ model contractions with $I-T^*T$
of finite rank, strict decrease already follows from K\'erchy's
divisibility criterion \cite[Theorem~14(iii)]{K13}, since
$\varphi_{\xi,t}/\varphi_{\xi,s}$ is nonconstant inner for $t>s$.

For the unilateral shift $S$ on the Hardy space $H^2$, both families coincide with
$\varphi_{\xi,t}H^2$, and the intersection can be computed by
point evaluation.
If $f=\varphi_{\xi,t}g_t$ for every $t>0$, then
$\norm{g_t}_{H^2}=\norm f_{H^2}$ and
\[
 |f(z)|\le \exp\bigl(-t\operatorname{Re}H_\sigma(\xi\bar z)\bigr)
             \frac{\norm f_{H^2}}{\sqrt{1-|z|^2}} \qquad(z\in\DD).
\]
Since $\operatorname{Re}H_\sigma>0$ on $\DD$, letting $t\to\infty$
gives $f=0$. In our second main result, the projection estimate
\eqref{estimate} takes the place of this pointwise bound.

In the separable case we apply Theorem~\ref{every} with $c=j$ on
increasing finite-dimensional subspaces $\mathcal E_j$ with dense union.
We combine the resulting measures into a single singular measure
so that each estimate holds for all sufficiently large $t$.
Since $\bigcup_j A \mathcal E_j$ is dense in $\mathcal N(A)^\perp$, this
gives \eqref{endpoint} uniformly in the rotation.

\Needspace{7\baselineskip}
\begin{thm}\label{chain}\resultmark{Theorem}
Let $T\in\BH$ be a contraction such that $T^*$ is strongly stable
and $A\ne0$. There exists an atomless singular probability measure $\sigma$ on $\TT$ such
that, for every $\xi\in\TT$, both families in \eqref{chainsdef}
are strictly decreasing chains of hyperinvariant subspaces
starting at $\HH$. Their orthogonal projections depend strongly
continuously on $t\in[0,\infty)$.

If $\HH$ is separable, $\sigma$ can be chosen so that
\begin{equation}\label{endpoint}
 \lim_{t\to\infty}\sup_{\xi\in\TT}
      \norm{P_{\LLL_{\xi,t}}x-P_{\mathcal N(A)}x}=0
                \qquad(x\in\HH)
\end{equation}
and
\begin{equation}\label{endpointM}
 \lim_{t\to\infty}\sup_{\xi\in\TT}\norm{P_{\MM_{\xi,t}}x}=0
                \qquad(x\in\mathcal N(A)^\perp).
\end{equation}
In the separable case, for this choice of $\sigma$ and every $\xi\in\TT$,
\begin{equation}\label{intersections}
   \bigcap_{t>0}\LLL_{\xi,t}=\mathcal N(A),\qquad
   \bigcap_{t>0}\MM_{\xi,t}\subseteq\mathcal N(A).
\end{equation}
For $T\in C_{10}$ on a separable space, the two chains coincide
and decrease to $\{0\}$.
\end{thm}
\begin{proof}
Choose $h_0$ with $Ah_0\ne0$ and increasing finite-dimensional
subspaces $\mathcal E_j$ such that
\[
             h_0,Th_0,\ldots,T^jh_0\in \mathcal E_j\qquad(j\ge1).
\]
If $\HH$ is separable, include also the first $j$ terms of a fixed
dense sequence in $\HH$. The condition on the orbit of $h_0$ will
be used to prove strict decrease even when $\HH$ is nonseparable.

For each $j\ge1$ apply Theorem~\ref{every} with $\mathcal E=\mathcal E_j$, $c=j$
and $\varepsilon=1$. Let $\mu_j$ be the resulting measure,
$\theta_j=\exp(-jH_{\mu_j})$ and $\LLL_\xi^{(j)}$ the space
$\LLL_\xi$ in \eqref{twoM} for $\theta_j$. Define the measure
\[
                       \sigma=\sum_{j\ge1}2^{-j}\mu_j .
\]
This is an atomless probability measure. It is singular since it
is carried by a countable union of compact null sets.

We first transfer \eqref{estimate} to the chains defined by this
single measure. For $t\ge j2^j$ we have $t\sigma\ge t2^{-j}\mu_j
\ge j\mu_j$. Hence $t\sigma-j\mu_j$ is a positive singular measure
and
\[
       \Theta_t=\exp(-H_{t\sigma-j\mu_j})\,\theta_j .
\]
By multiplicativity in Lemma~\ref{radial},
$\mathcal N(\theta_j(\xi T^*))\subseteq\mathcal N(F_{\xi,t})$.
Taking orthogonal complements and then adjoining $\mathcal N(A)$
as in \eqref{chainsdef} gives
\[
 \MM_{\xi,t}\subseteq\mathcal N(\theta_j(\xi T^*))^\perp,
 \qquad \LLL_{\xi,t}\subseteq\LLL_\xi^{(j)} .
\]
Thus $P_{\LLL_{\xi,t}}=P_{\LLL_{\xi,t}}P_{\LLL_\xi^{(j)}}$.
By \eqref{estimate} and $\norm A\le1$, for $h\in \mathcal E_j$ and
$t\ge j2^j$ we obtain
\[
 \sup_{\xi\in\TT}\norm{P_{\LLL_{\xi,t}}Ah}
 \le\sup_{\xi\in\TT}\norm{P_{\LLL_\xi^{(j)}}Ah}
 \le e^{-j}(\norm A+1)\norm h\le2e^{-j}\norm h .
\]

Fix $x\in\overline{\bigcup_j A\mathcal E_j}$ and let $\varepsilon>0$.
Choose $m\ge1$ and $h\in\mathcal E_m$ such that
$\norm{x-Ah}<\varepsilon/2$. With $h$ fixed, choose $j\ge m$ so large
that $2e^{-j}\norm h<\varepsilon/2$. Since $\mathcal E_m\subseteq\mathcal E_j$,
the preceding estimate applies to $h$. Thus for every $t\ge j2^j$,
\[
 \begin{aligned}
 \sup_{\xi\in\TT}\norm{P_{\LLL_{\xi,t}}x}
 &\le \norm{x-Ah}+\sup_{\xi\in\TT}\norm{P_{\LLL_{\xi,t}}Ah}\\
 &\le \norm{x-Ah}+2e^{-j}\norm h<\varepsilon .
 \end{aligned}
\]
Since the threshold $j2^j$ is independent of $\xi$, we obtain
\begin{equation}\label{limitK}
 \lim_{t\to\infty}\sup_{\xi\in\TT}\norm{P_{\LLL_{\xi,t}}x}=0 .
\end{equation}

If $\HH$ is separable, density of $\bigcup_j \mathcal E_j$ gives
$\overline{\bigcup_j A \mathcal E_j}=\overline{\mathcal R(A)}
=\mathcal N(A)^\perp$. As $\mathcal N(A)\subseteq\LLL_{\xi,t}$,
for every $x\in\HH$ we have
\[
 P_{\LLL_{\xi,t}}x-P_{\mathcal N(A)}x
     =P_{\LLL_{\xi,t}}(I-P_{\mathcal N(A)})x .
\]
Applying \eqref{limitK} to $(I-P_{\mathcal N(A)})x$ proves
\eqref{endpoint}. For $x\perp\mathcal N(A)$ we have
$\norm{P_{\MM_{\xi,t}}x}\le\norm{P_{\LLL_{\xi,t}}x}$,
so \eqref{limitK} also gives \eqref{endpointM}.

For fixed $\xi$, if $x$ belongs to every $\LLL_{\xi,t}$, then
$P_{\LLL_{\xi,t}}x=x$ for all $t>0$. By \eqref{endpoint},
$x=P_{\mathcal N(A)}x$. The reverse inclusion holds by definition,
and $\MM_{\xi,t}\subseteq\LLL_{\xi,t}$ gives the inclusion in
\eqref{intersections}. Finally, if $T\in C_{10}$, then
$\mathcal N(A)=\{0\}$. Thus \eqref{chainsdef} gives
$\LLL_{\xi,t}=\MM_{\xi,t}$ for all $t$, and \eqref{intersections}
shows that their common intersection is $\{0\}$.

We now prove strict decrease without assuming separability.
Fix $\xi\in\TT$ and suppress it in the notation. By \eqref{semi}, we have
\[
 \MM_{s+u}=\overline{\mathcal R(F_u^*F_s^*)}
           =\overline{F_u^*\MM_s}\qquad(s,u\ge0).
\]
Since $F_u^*$ commutes with $T$, it maps $\mathcal N(A)$ into
itself. By continuity, $F_u^*\LLL_s\subseteq
\overline{\mathcal N(A)+F_u^*\MM_s}$. Together with
$\MM_s\subseteq\LLL_s$, this gives
\[
 \LLL_{s+u}
    =\overline{\mathcal N(A)+F_u^*\MM_s}
    =\overline{\mathcal N(A)+F_u^*\LLL_s}.
\]
Suppose that $\LLL_{s+u}=\LLL_s$ for some $s\ge0$ and $u>0$.
Iterating this formula gives $\LLL_{s+ku}=\LLL_s$ for every
positive integer $k$. By \eqref{limitK}, this would force
\[
 P_{\LLL_s}x=\lim_{k\to\infty}P_{\LLL_{s+ku}}x=0
                       \qquad\left(x\in\overline{\bigcup_j A \mathcal E_j}\right).
\]

Take $y=F_s^*h_0\in\MM_s\subseteq\LLL_s$. To apply \eqref{limitK}
to $Ay$, let $p_n$ be the Taylor polynomial of $\Theta_s$ of order $n$
at zero. For fixed $0<r<1$, the inequality $\norm{r\xi T^*}\le r<1$ gives
\[
 p_n(r\xi T^*)^*\longrightarrow\Theta_s(r\xi T^*)^*
 \quad\text{in operator norm as }n\to\infty .
\]
Since $p_n(r\xi T^*)^*$ is a polynomial in $T$ of degree at most $n$,
our choice of $\mathcal E_n$ gives $p_n(r\xi T^*)^*h_0\in\mathcal E_n$
for $n\ge1$. Passing to the limit in $n$, we obtain
$\Theta_s(r\xi T^*)^*h_0\in\overline{\bigcup_j\mathcal E_j}$.
Now let $r\uparrow1$. By Lemma~\ref{radial},
\[
 \Theta_s(r\xi T^*)^*h_0\longrightarrow F_s^*h_0=y .
\]
Thus $y\in\overline{\bigcup_j\mathcal E_j}$ and, by continuity of $A$,
$Ay\in\overline{\bigcup_j A\mathcal E_j}$. Hence $P_{\LLL_s}Ay=0$.
But $y\in\LLL_s$, so \eqref{identity} gives
\[
  0=\langle P_{\LLL_s}Ay,y\rangle
   =\langle Ay,y\rangle
   =\langle F_sAF_s^*h_0,h_0\rangle
   =\langle Ah_0,h_0\rangle>0 .
\]
This proves $\LLL_{s+u}\subsetneq\LLL_s$ for every $u>0$.
If $\MM_{s+u}=\MM_s$, adjoining $\mathcal N(A)$ and taking
closures would give $\LLL_{s+u}=\LLL_s$ by \eqref{chainsdef}.
Thus $\MM_{s+u}\subsetneq\MM_s$ as well.

It remains to prove strong continuity of the projections.
First, since $\Theta_\delta$ is inner and $\Theta_\delta(0)=e^{-\delta}$,
\[
 \norm{\varphi_{\xi,\delta}-1}_{H^2}^2
   =\norm{\Theta_\delta-1}_{H^2}^2=2-2e^{-\delta}\longrightarrow0
   \qquad(\delta\downarrow0).
\]
As in Lemma~\ref{radial}, the multipliers $M_{\varphi_{\xi,\delta}}$
therefore converge strongly to $I$, first on vector polynomials and
then by contractivity on $H^2(\HH)$. By \eqref{model},
$F_\delta^*=J^*M_{\varphi_{\xi,\delta}}J\to I$ strongly. The contractions
$F_\delta$ also converge strongly to $I$, since for each $x\in\HH$,
\[
 \norm{F_\delta x-x}^2
 \le 2\norm x^2-2\operatorname{Re}\langle x,F_\delta^*x\rangle
 \longrightarrow0 .
\]

Take $P_t=P_{\MM_t}$ for all $t\ge0$, or $P_t=P_{\LLL_t}$ for all
$t\ge0$. The formulas for $\MM_{t+\delta}$ and $\LLL_{t+\delta}$
above give $F_\delta^*\mathcal R(P_t)\subseteq\mathcal R(P_{t+\delta})$
in either case. Hence $(I-P_{t+\delta})F_\delta^*P_t=0$ for $\delta>0$.
Replacing $t$ by $t-\delta$ and taking adjoints gives
$P_{t-\delta}F_\delta(I-P_t)=0$ for $0<\delta<t$.
By monotonicity of the projections, we obtain
\[
 \begin{aligned}
 (P_{t-\delta}-P_t)x
     &=P_{t-\delta}(I-F_\delta)(I-P_t)x &&(0<\delta<t),\\
 (P_t-P_{t+\delta})x
     &=(I-P_{t+\delta})(I-F_\delta^*)P_tx &&(\delta>0).
 \end{aligned}
\]
As $\delta\downarrow0$, both right hand sides tend to zero,
since $(I-P_t)x$ and $P_tx$ are fixed and the outer projections
are contractions. The second identity also gives right continuity
at zero. For $s<t$, strict decrease makes $P_s-P_t$ a nonzero
orthogonal projection, so $\norm{P_s-P_t}=1$.
\end{proof}

\Needspace{7\baselineskip}
We next consider the compressions to the orthogonal differences of either chain.

\begin{cor}\label{compression}\resultmark{Corollary}
For $\sigma$ as in Theorem~\ref{chain}, $\xi\in\TT$ and $0\le s<t$,
each of the subspaces
\[
      \MM_{\xi,s}\ominus\MM_{\xi,t},\qquad
      \LLL_{\xi,s}\ominus\LLL_{\xi,t}
\]
is infinite dimensional. The compression $C$ of $T$ to either subspace
satisfies $\Theta_{t-s}(\xi C^*)=0$ and belongs to $C_{00}$.
\end{cor}
\begin{proof}
Fix $\xi\in\TT$ and write $\KK_u=\MM_{\xi,u}$ for all $u\ge0$
or $\KK_u=\LLL_{\xi,u}$ for all $u\ge0$. Omit $\xi$ from the
subscripts of $F_{\xi,u}$. For any partition $s=s_0<\cdots<s_n=t$,
the $n$ subspaces $\KK_{s_{j-1}}\ominus\KK_{s_j}$ are mutually orthogonal
in $\KK_s\ominus\KK_t$ and nonzero by strict decrease. Choosing a unit
vector in each gives $\dim(\KK_s\ominus\KK_t)\ge n$ for every $n$.

By \eqref{semi}, $F_{t-s}^*F_s^*=F_t^*$, whence
$F_{t-s}^*\MM_s\subseteq\MM_t$ since
$\MM_u=\overline{\mathcal R(F_u^*)}$. Also $F_{t-s}^*$ commutes
with $T$ and thus preserves $\mathcal N(A)$. By \eqref{chainsdef},
$F_{t-s}^*\LLL_s\subseteq\LLL_t$ as well. Hence for either chain
\[
             F_{t-s}\KK_t^\perp\subseteq\KK_s^\perp .
\]
Both $\KK_s^\perp$ and $\KK_t^\perp$ are $T^*$-invariant.
Thus, relative to $\HH=\KK_s^\perp\oplus(\KK_s\ominus\KK_t)\oplus\KK_t$,
\[
 T^*=\begin{pmatrix} *&*&*\\0&C^*&*\\0&0&*\end{pmatrix},
 \qquad
 F_{t-s}=\begin{pmatrix} *&*&*\\0&0&*\\0&0&*\end{pmatrix}.
\]
The compression $C$ is a contraction since
$\norm{Cx}=\norm{P_{\KK_s\ominus\KK_t}Tx}\le\norm{Tx}\le\norm x$
for $x\in\KK_s\ominus\KK_t$. By triangularity, the middle diagonal
block of $T^{*n}$ is $C^{*n}$. Hence
\[
 C^{*n}x=P_{\KK_s\ominus\KK_t}T^{*n}x\longrightarrow0 ,
\]
and $C^*$ is strongly stable.

Write $\Theta_{t-s}(z)=\sum_{n\ge0}u_nz^n$. For $0<r<1$, both
$\norm{r\xi C^*}$ and $\norm{r\xi T^*}$ are at most $r$, so the
two Taylor series converge absolutely in operator norm. Thus
\[
 \begin{aligned}
 \Theta_{t-s}(r\xi C^*)x
   &=\sum_{n\ge0}u_nr^n\xi^n C^{*n}x\\
   &=P_{\KK_s\ominus\KK_t}\sum_{n\ge0}u_nr^n\xi^n T^{*n}x\\
   &=P_{\KK_s\ominus\KK_t}\Theta_{t-s}(r\xi T^*)x .
 \end{aligned}
\]
Letting $r\uparrow1$ and using Lemma~\ref{radial} for $T$ and $C$,
we obtain from the matrix of $F_{t-s}$ that
\[
 \Theta_{t-s}(\xi C^*)x=P_{\KK_s\ominus\KK_t}F_{t-s}x=0 .
\]

It remains to prove strong stability of $C$. Let
$A_C=\sot_{n\to\infty} C^{*n}C^n$. Since $\Theta_{t-s}$ is inner
and $C^*$ is strongly stable, \eqref{identity} applied to $C$ gives
\[
       A_C=\Theta_{t-s}(\xi C^*)A_C\Theta_{t-s}(\xi C^*)^*=0 .
\]
Consequently $\lim_n\norm{C^nx}^2=\langle A_Cx,x\rangle=0$
by \eqref{asym}, so $C\in C_{00}$.
\end{proof}

For $T\in C_{01}$ on a separable space, applying
Theorem~\ref{chain} to $T^*$ and taking orthogonal complements
gives increasing chains with strongly continuous projections
converging from $0$ to $I$. The compressions still belong to $C_{00}$ by
Corollary~\ref{compression} and passage to adjoints.

\Needspace{7\baselineskip}
The inclusion in \eqref{intersections} can be strict for every rotation.

\begin{ex}\label{limits}\resultmark{Example}
There exist a contraction $T$ on a separable Hilbert space with
strongly stable adjoint and a single measure $\sigma$ as in
Theorem~\ref{chain} such that, for every $\xi\in\TT$,
\[
 \bigcap_{t>0}\MM_{\xi,t}=\{0\},\qquad
 \bigcap_{t>0}\LLL_{\xi,t}=\mathcal N(A),\qquad
 \dim\mathcal N(A)=\infty .
\]
\end{ex}
\begin{proof}
Choose $\sigma$ as in Theorem~\ref{chain} for the shift $S$ on $H^2$.
Since $\Theta_t(S^*)=M_{\varphi_{1,t}}^*$, the kernels increase with
$t$ and, by \eqref{intersections} for $S$,
\[
 \left(\bigcup_{t>0}\mathcal N(\Theta_t(S^*))\right)^\perp
 =\bigcap_{t>0}\varphi_{1,t}H^2=\{0\}.
\]
Thus the union is dense in $H^2$.
Let $(p_j)_{j\ge1}$ list the monomials $1,z,z^2,\ldots$, each infinitely often.
Choose $t_j>0$ and $f_j\in\mathcal N(\Theta_{t_j}(S^*))$ with
$\norm{f_j-p_j}_{H^2}\le2^{-j}$.

Set $n_0=0$. For $k\ge1$, strong stability of $S^*$ allows us to
choose $n_k>n_{k-1}$ so that $\norm{S^{*n_k}(f_j-p_j)}_{H^2}\le2^{-k}$
for the finitely many $j<k$. For $j\ge k$ this bound follows from
contractivity. Thus for all $j\ge1$ and $k\ge0$,
\[
  \norm{S^{*n_k}(f_j-p_j)}_{H^2}^2\le\min\{4^{-j},4^{-k}\}.
\]
Let $H_b$ consist of the functions $f\in H^2$ for which
\[
  \norm f_b^2=\sum_{k\ge0}\norm{S^{*n_k}f}_{H^2}^2<\infty .
\]
For $f(z)=\sum_{n\ge0}a_nz^n$, Parseval's identity and a change
in the order of summation give
\[
  \norm f_b^2=\sum_{k\ge0}\sum_{n\ge n_k}|a_n|^2
       =\sum_{n\ge0}b_n|a_n|^2,\qquad
  b_n=k+1\quad(n_k\le n<n_{k+1}).
\]
Indeed, for $n_k\le n<n_{k+1}$ the coefficient $|a_n|^2$ occurs
in precisely the first $k+1$ sums. Thus $H_b$ is a Hilbert space
with orthogonal basis $(z^n)_{n\ge0}$ and $\norm{z^n}_b^2=b_n$.

For each fixed $k$, $\norm{S^{*n_k}(f_j-p_j)}_{H^2}^2\to0$ as
$j\to\infty$. The bound $4^{-k}$ is summable in $k$, so
$f_j-p_j\in H_b$ and dominated convergence gives
\[
 \norm{f_j-p_j}_b^2
     =\sum_{k\ge0}\norm{S^{*n_k}(f_j-p_j)}_{H^2}^2\longrightarrow0 .
\]
Hence $f_j\in H_b$, and each monomial is the limit in $H_b$ of
a subsequence of $(f_j)$.

Since $b_n$ is nondecreasing, the backward shift $B$ on $H_b$ is a
contraction. Its powers eventually annihilate every polynomial.
For the adjoint we have
\[
 B^{*m}z^n=\frac{b_n}{b_{n+m}}z^{n+m},\qquad
 \norm{B^{*m}z^n}_b^2=\frac{b_n^2}{b_{n+m}}\longrightarrow0 .
\]
By density of the polynomials and contractivity, $B\in C_{00}$.
Since $b_n\ge1$, the inclusion $J\colon H_b\to H^2$ is bounded and satisfies $JB=S^*J$. Passing
from polynomials to the radial limits in Lemma~\ref{radial} gives
\[
  J\Theta_{t_j}(B)f_j=\Theta_{t_j}(S^*)Jf_j=0 .
\]
Since $J$ is injective, $f_j\in\mathcal N(\Theta_{t_j}(B))$.
The kernels increase with $t$, so their union is a linear subspace.
Its closure contains every monomial and hence all of $H_b$.
Since the unitaries $U_\xi f(z)=f(\xi z)$ satisfy $U_\xi^*BU_\xi=\xi B$,
\[
       \overline{\bigcup_{t>0}\mathcal N(\Theta_t(\xi B))}=H_b
                                        \qquad(\xi\in\TT).
\]

Now take $T=B^*\oplus S$ on $H_b\oplus H^2$. Then $T^*$ is strongly
stable and $A=0\oplus I$. By \eqref{chainsdef},
\[
 \MM_{\xi,t}=\mathcal N(\Theta_t(\xi B))^\perp\oplus\varphi_{\xi,t}H^2,
 \qquad \LLL_{\xi,t}=H_b\oplus\varphi_{\xi,t}H^2 .
\]
The intersections follow by density and $\bigcap_{t>0}\varphi_{\xi,t}H^2=\{0\}$.
The shift summand gives strict decrease and \eqref{endpoint},
and strong continuity follows as in Theorem~\ref{chain}.

For $T=0\oplus S$ on $\mathbb C\oplus H^2$, both intersections equal
$\mathbb C\oplus\{0\}$ since $\Theta_t(0)=e^{-t}\ne0$.
\end{proof}

\Needspace{9\baselineskip}
\bigskip
\begingroup
\small
\noindent\textbf{Acknowledgements.}
In preparing this manuscript, the author used ChatGPT to help with
the proofs and examples, improve the organization and clarity
of the exposition, and identify relevant literature. The author takes
full responsibility for all results and proofs.

\smallskip
\noindent\textbf{Funding.}
This research received no external funding.

\smallskip
\noindent\textbf{Competing interests.}
The author declares no competing interests.

\smallskip
\noindent\textbf{Data availability.}
No datasets were generated or analyzed during this study.
\par\endgroup

\Needspace{5\baselineskip}
\renewcommand{\bibliofont}{\small}

\end{document}